\documentclass[11pt]{article}
\usepackage[T1]{fontenc}
\usepackage{lmodern,amsmath,amssymb,amsthm,geometry,microtype}
\usepackage[hidelinks]{hyperref}
\newtheorem*{theorem}{Theorem}
\newcommand{\Z}{\mathbb Z}
\newcommand{\Tor}{\operatorname{Tor}}
\newcommand{\Inn}{\operatorname{Inn}}
\newcommand{\xx}{\mathbf{x}}
\title{The inner group order annihilates torsion in the rack homology of a finite connected quandle}
\author{Amir Saki and Usef Faghihi}
\date{}
\hypersetup{
  pdftitle={The inner group order annihilates torsion in the rack homology of a finite connected quandle},
  pdfauthor={Amir Saki and Usef Faghihi}
}
\begin{document}
\maketitle
\begin{abstract}
Let \(X\) be a finite connected quandle. We prove that
\(|\Inn(X)|\) annihilates the torsion in every integral rack homology group of \(X\).
The same conclusion holds for quandle homology. This proves the
annihilation conjecture of Przytycki and Yang for finite connected quandles.
We sum the transfers associated with the orbit maps \(\Inn(X)\to X\) and
show that \(|\Inn(X)|\) annihilates the kernel of the projection from
shadow to ordinary rack homology. A chain section gives the result by
induction on the degree.
\end{abstract}

\section{Introduction}

Let \(X\) be a finite quandle. Write \(H_n^R(X)\) and \(H_n^Q(X)\)
for its integral rack and quandle homology groups, respectively.
For an abelian group \(A\), let \(\Tor A\) denote its torsion subgroup.
The inner automorphism group \(\Inn(X)\) is generated by the right
translations of \(X\). If \(X\) is connected, this group acts transitively.

Litherland and Nelson proved that \(|X|^n\) annihilates the torsion in
degree \(n\) for finite racks with homogeneous orbits
\cite[Theorem~1.1]{LN}. An orbit is homogeneous if
the number of \(z\in X\) with \(a*z=b\) is constant for all pairs
\(a,b\) in that orbit.
Etingof and Gra\~na showed that for any finite rack, every prime occurring in the torsion divides the order of its
inner automorphism group \cite[Corollary~4.3]{EG}. The latter result
restricts the torsion primes. An annihilation bound also limits the
powers of those primes that can occur in the orders of torsion classes.

Niebrzydowski and Przytycki proved that \(3\) annihilates the torsion in
the rack homology of the dihedral quandle of order \(3\)~\cite{NP}.
Nosaka obtained a bound by the quandle order for the torsion in the
quandle homology of finite connected Alexander quandles~\cite{Nosaka}.
Przytycki and Yang proved that \(|X|\) annihilates rack homology torsion
for every finite quasigroup quandle \cite[Theorem~2.1]{PY}. Here
quasigroup means that \(y\mapsto x*y\) is bijective for each \(x\in X\).
A bound by \(|X|\) can fail for a finite connected quandle. For
example, the six-element quandle \(QS(6)\) has
\(H_3^Q(QS(6))\cong\Z/24\Z\) \cite[Remark~2.4]{PY}.
Its inner automorphism group has order \(24\)
\cite[\S5, footnote~4 of the preprint]{PY}. Przytycki and Yang also obtained bounds for
finite \(m\)-almost quasigroup quandles. Their examples include
connected quandles of orders \(6\) and \(12\) for which the inner
automorphism group order is an annihilator \cite[Theorem~3.2 and
Example~4.1]{PYAQ}.

Przytycki and Yang conjectured that \(|\Inn(X)|\) annihilates rack
homology torsion for each finite connected quandle \(X\)
\cite[\S5, footnote~4 of the preprint]{PY}. Yang proved the bound under
an additional hypothesis~\cite{Yang}. More recently, Nosaka computed
the integral quandle homology of regular cyclic Alexander quandles and
the tetrahedral quandle in all positive degrees
\cite[Corollary~6.9 and Theorem~B]{NosakaLoop}. We prove the inner group
bound for every finite connected quandle.

\begin{theorem}
Let \(X\) be a nonempty finite connected quandle, and put \(G=\Inn(X)\).
Then \( |G|\Tor H_n^R(X)=|G|\Tor H_n^Q(X)=0\) for every \(n\ge1\).
\end{theorem}

We use the complexes of rack chains with coefficients in a set and the
chain section described by Clauwens \cite[\S2.3]{Cl}. For each \(a\in X\),
we consider the transfer along the orbit map \(g\mapsto a^g\). The orbit
maps induce a common map on homology. Summing their transfers shows that
the kernel of the projection from shadow to ordinary rack homology is
annihilated by \(|G|\).

\section{Preliminaries and notation}

\subsection{Quandles and right actions}

Let \(X\) be a set with a binary operation \(*\). For each \(z\in X\),
let \(r_z\) be the right translation given by \(r_z(x)=x*z\).
The pair \((X,*)\) is a rack if each \(r_z\) is bijective and
\((x*y)*z=(x*z)*(y*z)\) for all \(x,y,z\in X\). It is a quandle if
also \(x*x=x\) for each \(x\in X\). The rack identity implies that
each \(r_z\) is an automorphism. Put \(G=\Inn(X)=\langle r_z:z\in X\rangle\).
A rack is connected if \(G\) acts transitively on \(X\).
We use right actions, so \(y^{gh}=(y^g)^h\) and \(y^{r_z}=y*z\).
Throughout the proof, \(X\) is a nonempty finite connected quandle.

\subsection{Rack chains and quandle chains}

All chain groups and homology groups have integral coefficients.
For a set \(S\), let \(\Z[S]\) denote the free abelian group with basis
\(S\). If \(Y\) is a right \(G\)-set and \(n\ge0\), put
\(C_n(Y;X)=\Z[Y\times X^n]\), where \(X^0\) consists of the empty
tuple. Write \(\xx=(x_1,\ldots,x_n)\), so that a generator is
\((y;\xx)\) for \(y\in Y\) and \(\xx\in X^n\).
For each \(1\le i\le n\), let \(d_i^0\) delete \(x_i\), leaving
\(y\) unchanged, and define \(d_i^1\) by
\[
d_i^1(y;\xx)=(y^{r_{x_i}};x_1*x_i,\ldots,x_{i-1}*x_i,x_{i+1},\ldots,x_n).
\]
The boundary is \(\partial=\sum_{i=1}^n(-1)^i(d_i^0-d_i^1)\),
with \(\partial=0\) in degree zero. We put
\[
R=C_*(\{*\};X),\qquad E=C_*(X;X),\qquad D=C_*(G;X),
\]
using the trivial, natural, and right regular actions, respectively.
Thus \(R\) is the ordinary rack chain complex of \(X\) and
\(H_n(R)=H_n^R(X)\). The degenerate subcomplex \(C_*^{\mathrm{deg}}(X)\)
of \(R\) is generated by tuples with \(x_i=x_{i+1}\) for some \(i\).
The quotient \(R/C_*^{\mathrm{deg}}(X)\) is the quandle chain complex,
whose homology is \(H_n^Q(X)\). The integral splitting theorem of
Litherland and Nelson \cite[Theorem~2.1]{LN} implies that \(H_n^Q(X)\)
is a direct summand of \(H_n^R(X)\).
If a torsion class \(u\) has order \(m\), then \(|G|u=0\) if and
only if \(m\) divides \(|G|\).

\subsection{The shadow complex and the degree shift}

We call \(E=C_*(X;X)\) the shadow complex. Let \(\pi:E\to R\)
be the chain map that forgets the first coordinate \(y\).
The degree shift \(H_n(E)\cong H_{n+1}^R(X)\) is induced by sending
\((y;\xx)\) to \((-1)^n(y,x_1,\ldots,x_n)\). Indeed, the first two
face maps \(d_1^0\) and \(d_1^1\) in the ordinary rack complex agree.
For each \(1\le i\le n\), the \((i+1)\)-st faces of
\((y,x_1,\ldots,x_n)\) are the \(i\)-th faces of \((y;\xx)\)
with the opposite sign in the boundary. The factor \((-1)^n\)
accounts for this sign. Since the degree-one boundary of \(R\)
is zero, the shift holds also for \(n=0\).

\section{Orbit maps and transfer}
For each \(a,y\in X\), let \(F_a(y)=\{g\in G:a^g=y\}\).
Since \(G\) acts transitively, we may choose \(g_0\in F_a(y)\).
An element \(g\in G\) lies in \(F_a(y)\) if and only if
\(gg_0^{-1}\) fixes \(a\). Thus
\(F_a(y)=\operatorname{Stab}_G(a)g_0\), where
\(\operatorname{Stab}_G(a)\) is the stabilizer of \(a\).
By the orbit--stabilizer theorem, each fibre has size \(h=|G|/|X|\).

For each \(a\in X\), let \(q_a:D\to E\) be the chain map induced
by the orbit map \(g\mapsto a^g\), and let \(t_a:E\to D\) be its transfer.
On generators, the maps are given by
\[
q_a(g;\xx)=(a^g;\xx),\qquad
t_a(y;\xx)=\sum_{\{g\in G:\ a^g=y\}}(g;\xx).
\]
Also put \(t(\xx)=\sum_{g\in G}(g;\xx)\), a map from \(R\) to \(D\).
These maps use the same sum over fibres as the covering transfers
discussed by Clauwens \cite[\S4.1]{Cl}. We verify the chain identities
directly. For each \(i\), let \(\xx_i'\) be the tuple obtained by
deleting \(x_i\) from \(\xx\) and applying \(r_{x_i}\) to its preceding
entries. The map \(g\mapsto gr_{x_i}\) sends \(F_a(y)\) bijectively to
\(F_a(y*x_i)\), with inverse \(k\mapsto kr_{x_i}^{-1}\). Hence
\[
\begin{aligned}
d_i^1t_a(y;\xx)
 &=\sum_{g\in F_a(y)}(gr_{x_i};\xx_i')\\
 &=\sum_{k\in F_a(y*x_i)}(k;\xx_i')
 =t_a d_i^1(y;\xx).
\end{aligned}
\]
For \(q_a\), commutation with \(d_i^1\) follows from
\(a^{gr_{x_i}}=(a^g)*x_i\). For \(t\), it follows since right multiplication
by \(r_{x_i}\) permutes \(G\). The face \(d_i^0\) leaves the coefficient
coordinate unchanged, so each map commutes with \(d_i^0\) as well.

Each of the \(h\) terms of \(t_a(y;\xx)\) is sent by \(q_a\) to
\((y;\xx)\). Thus \(q_at_a=h\,\mathrm{id}_E\).
Moreover,
\[
                 \sum_{a\in X}t_a=t\pi .
\]
Indeed, for fixed \(y\) and \(g\), the equation \(a^g=y\) has exactly one
solution \(a=y^{g^{-1}}\).

\paragraph{The dihedral quandle of order three.}
Let \(X=\Z/3\Z\) with \(x*y=2y-x\). The three right translations are the
three transpositions of \(X\), so \(G=S_3\) and \(h=2\).
Fix \(y=0\). For each \(a\in\{0,1,2\}\), exactly two permutations carry
\(a\) to \(0\). Applying \(q_a t_a\) to \((0;\xx)\) therefore gives
\(2(0;\xx)\). When the three transfers \(t_a\) are added, their six
terms contain every permutation exactly once. For each degree \(n\), the factor obtained by summing the three
composites is \(3h=|G|\).

\section{A chain homotopy between orbit maps}

We show that the maps \(q_a\) induce the same map on homology.
For each \(a,z\in X\) and \(n\ge0\), define \(P_{a,z}:D_n\to E_{n+1}\) by
\[
 P_{a,z}(g;\xx)=(a^g;z^g,x_1,\ldots,x_n).
\]
The first pair of faces contributes \(q_{a*z}-q_a\), since
\(a^g*z^g=(a*z)^g\). For \(1\le i\le n\), the faces indexed by \(i+1\)
commute with insertion and have the opposite sign to the faces indexed by
\(i\) in \(P_{a,z}\partial\). In the upper face this uses
\(z^g*x_i=z^{gr_{x_i}}\). Thus
\[
                 \partial P_{a,z}+P_{a,z}\partial=q_{a*z}-q_a .
\]
More explicitly, the boundary of the inserted chain separates as
\[
\begin{aligned}
\partial_E P_{a,z}(g;\xx)
  &=\bigl((a*z)^g;\xx\bigr)-(a^g;\xx)\\
  &\quad+\sum_{i=1}^n(-1)^{i+1}
       P_{a,z}(d_i^0-d_i^1)(g;\xx).
\end{aligned}
\]
In the upper face the first two entries are \(a^g*x_i=a^{gr_{x_i}}\)
and \(z^g*x_i=z^{gr_{x_i}}\). In the lower face both entries stay fixed.
Thus the last sum equals \(-P_{a,z}\partial_D(g;\xx)\).
For \(n=0\), the sum is empty and the boundary consists of its first
two terms. If \(c\in D_n\) is a cycle, the homotopy identity gives
\[
            q_{a*z}(c)-q_a(c)=\partial_E P_{a,z}(c).
\]
Thus \((q_{a*z})_*=(q_a)_*\) for each \(a,z\in X\). Applying the
same equality with \(a\) replaced by \(a^{r_z^{-1}}\) gives
\((q_a)_*=(q_{a^{r_z^{-1}}})_*\). Since the \(r_z\) generate \(G\)
and \(G\) acts transitively, all the induced maps agree.
Let \(q_*\) denote their common value. Summing the two transfer
identities gives, in each degree \(n\ge0\),
\[
 |G|\,\mathrm{id}_{H_n(E)}
 =\sum_{a\in X}(q_a)_*(t_a)_*
 =q_*t_*\pi_* .
 \tag{1}
\]
If \(u\in\ker\pi_*\), then \(q_*t_*\pi_*(u)=0\). Hence (1) gives
\(|G|u=0\).

\section{The splitting and the torsion bound}
For each \(n\ge1\), define \(s_n:R_n\to E_n\) by
\[
 s_n(x_1,\ldots,x_n)=(x_1;x_1,\ldots,x_n).
\]
In degree zero, choose \(s_0(*)\) to be any element of \(X\).
The first faces of \(s_n\) agree because \(x_1*x_1=x_1\).
The remaining faces commute with \(s\), and \(\pi s=\mathrm{id}_R\).
This is Clauwens' section after the degree shift
\cite[\S2.3, Propositions 1--2 in the preprint]{Cl}.
For each \(n\ge0\), put \(K_n=\ker(\pi_*:H_n(E)\to H_n(R))\).
The section and (1) give
\[
 H_{n+1}^R(X)\cong H_n^R(X)\oplus K_n,\qquad |G|K_n=0.
 \tag{2}
\]
For \(n\ge2\) and \(i>1\), the face \(d_i^1\) changes both copies
of \(x_1\) to \(x_1*x_i\), and \(d_i^0\) leaves both unchanged.
It follows that each of these faces commutes with \(s\). In degree
one, \(\partial_E(x;x)=(x*x)-(x)=0\), as required.

The splitting in (2) can also be seen on an individual class \(v\in H_n(E)\).
The class \(v\) is sent to
\[
       \bigl(\pi_*v,\ v-s_*\pi_*v\bigr)\in H_n(R)\oplus K_n .
\]
The second coordinate is in \(K_n\) because \(\pi_*s_*=\mathrm{id}\).
The inverse sends \((w,k)\) to \(s_*w+k\).

The boundaries of rack two-chains generate the subgroup spanned by
\(y-y*z\) for \(y,z\in X\). Since \(X\) is connected, all generators
of \(R_1\) represent the same class, so \(H_1^R(X)\cong\Z\). In particular
\(H_3^R(X)\cong\Z\oplus K_1\oplus K_2\). Its torsion is annihilated by \(|G|\). Iterating (2) gives the explicit decomposition
\[
       H_n^R(X)\cong \Z\oplus\bigoplus_{j=1}^{n-1}K_j .
\]
Each \(K_j\) is annihilated by \(|G|\) and therefore consists entirely
of torsion. For \(n=1\), the direct sum over \(j\) is empty.
It follows that \(|G|\Tor H_n^R(X)=0\) for every \(n\ge1\).
Since \(H_n^Q(X)\) is a direct summand of \(H_n^R(X)\),
we also have \(|G|\Tor H_n^Q(X)=0\). \hfill\(\square\)

\section*{Use of generative AI}

Under the authors' direction and supervision, OpenAI's ChatGPT was used
in parts of the development and verification of the arguments and in the
preparation of this manuscript. The authors take responsibility for the
contents of the manuscript.

\medskip
\noindent Amir Saki and Usef Faghihi\\
Universit\'e du Qu\'ebec \`a Trois-Rivi\`eres, Trois-Rivi\`eres, Qu\'ebec, Canada\\
\texttt{amir.saki.math@gmail.com}, \texttt{usef.faghihi@uqtr.ca}

\end{document}